\documentclass[10pt, reqno]{amsart} 
\usepackage[utf8]{inputenc}
\usepackage [english]{babel}
\usepackage{a4wide}
\usepackage{amssymb}
\usepackage{amsmath}
\usepackage{graphicx}
\usepackage{amsthm}
\usepackage{amsbsy}
\usepackage{mathrsfs}
\usepackage{amsfonts}
\usepackage{mathtools}
\usepackage{verbatim}
\usepackage{tikz}
\usepackage{tikz-cd}
\usetikzlibrary{cd}
\usepackage{amscd}
\usepackage{hyperref}
\usepackage{xcolor}
\hypersetup{
	colorlinks,
	linkcolor={red!50!black},
	citecolor={blue!50!black},
	urlcolor={blue!80!black}
}
\usepackage[utf8]{inputenc}
\usepackage [english]{babel}
\usepackage{a4wide}
\usepackage{amssymb}
\usepackage{amsmath}
\usepackage{graphicx}
\usepackage{amsthm}
\usepackage{amsbsy}
\usepackage{mathrsfs}
\usepackage{amsfonts}
\usepackage{mathtools}
\usepackage{verbatim}
\usepackage{tikz}
\usepackage{tikz-cd}
\usetikzlibrary{cd}
\usepackage{amscd}
\usepackage{hyperref}
\usepackage{xcolor}
\hypersetup{
	colorlinks=true,
	linkcolor={red!50!black},
	citecolor={blue!50!black},
	urlcolor={blue!80!black}
    }
\usepackage[normalem]{ulem}
\usepackage{cleveref}   
\usepackage[all]{xy}
\usepackage{xcolor}
\theoremstyle{plain}
\usepackage[margin=1in,a4paper]{geometry}
\usepackage{relsize}
\usepackage{lipsum}
\usepackage[autostyle]{csquotes}
\usepackage{relsize}
\usepackage{enumitem}  
\usepackage{titlesec}
\usepackage{setspace}
\usepackage{adjustbox}
\usepackage{crossreftools}
\makeatletter
\def\section{\@startsection{section}{1}{\z@}%
  {-3.5ex \@plus -1ex \@minus -.2ex}%
  {2.3ex \@plus .2ex}%
  {\normalfont\Large\bfseries\raggedright}} 
\makeatother

\allowdisplaybreaks
\titleformat{\section}
{\centering\large\sc}{\thesection.}{1em}{}
\titleformat{\subsection}
{\centering\normalfont\bfseries}{\thesubsection.}{1em}{}
\titleformat{\subsubsection}[runin]
{\normalfont\normalsize\bfseries}{\thesubsubsection.}{1em}{}

\newcommand{\gal}{\operatorname{Gal}}

\newcommand{\rank}{\operatorname{rank}}

\newcommand{\Z}{\mathbb{Z}}
\newcommand{\Q}{\mathbb{Q}}
\newcommand{\C}{\mathbb{C}}

\newcommand{\F}{{\mathbb{F}}}

\newcommand{\longr}{\longrightarrow}

\newcommand{\lra}{\longrightarrow}

\newcommand{\Gal}{\mathrm{Gal}}

\newcommand{\ord}{\mathrm{ord}}

\newcommand{\sel}{{\mathrm{Sel}}}

\makeatletter

\renewcommand\subsection{\@startsection{subsection}{2}{\z@}%
{-2.25ex\@plus -1ex \@minus -.2ex}%
{1ex \@plus .2ex}%
{\normalfont\scshape\raggedright}}
\makeatother

\usepackage[OT2,T1]{fontenc}
\DeclareSymbolFont{cyrletters}{OT2}{wncyr}{m}{n}
\DeclareMathSymbol{\Sha}{\mathalpha}{cyrletters}{"58}

\usepackage{listings}
\usepackage{xcolor}

\newtheorem{theorem}{Theorem}[section]
\newtheorem*{theorem*}{Theorem}
\newtheorem{corollary}[theorem]{Corollary}
\newtheorem{lemma}[theorem]{Lemma}
\newtheorem*{lemma*}{Lemma}
\newtheorem{proposition}[theorem]{Proposition}

\theoremstyle{definition}

\newtheorem{remark}[theorem]{Remark}

\newtheorem*{heegnerhyp*}{Heegner Hypothesis[Heg]}
\numberwithin{figure}{section}			
\numberwithin{table}{section}				
\makeatletter
\newcommand{\myitem}[1]{%
\item[#1]\protected@edef\@currentlabel{#1}%
}
\makeatother

\begin{document}
	\title{ Power-saving bounds for analytic and Mordell-Weil Ranks of Elliptic Curves Over Cyclotomic Fields} 
	\author{Sudhanshu Shekhar \and  L. Narendra Singh  \and Saurabh Kumar  Singh}

 \address{Indian Institute of Technology Kanpur, Kalyanpur, Kanpur--208016}
 \email{ sudhansh@iitk.ac.in}
     
 \address{Indian Institute of Technology Kanpur, Kalyanpur, Kanpur--208016}
\email{ lnarendra24@iitk.ac.in}

 \address{Indian Institute of Technology Kanpur, Kalyanpur, Kanpur--208016}
\email{skumar.bhu12@gmail.com, saurabs@iitk.ac.in}


\begin{abstract}
Let $E$ be an elliptic curve defined over $\mathbb{Q}$, and let $K_q=\mathbb{Q}(\zeta_q)$ be the $q$-th cyclotomic field, where $q$ is a prime.  We establish power-saving bounds for both analytic rank and Mordell-Weil rank of $E$ over $ K_q$ by showing that, for every $ \varepsilon> 0$ 
$$ \rank_{an}E(K_q)\ll_{E,\varepsilon}q^{7/10+\varepsilon},  \text{   and  }   \rank E(K_q)\ll_{E,\varepsilon}q^{7/10+\varepsilon}. $$
On the analytic side, this improves the previous bound on the exponent from $ 45/52$ to $7/10$. On the algebraic side, we combine the resulting non-vanishing theorem with Kato's work and uniform estimates for Selmer groups over cyclotomic subextensions. In particular, both rank bounds are unconditional and exhibit a power saving relative to the degree of the cyclotomic extension.

\end{abstract}

	\maketitle

\section{Introduction}
Let $E/\mathbb{Q}$ be an elliptic curve of conductor $N$, and let $K_q=\mathbb{Q}(\zeta_q)$ be a cyclotomic field for a prime $q$ and a primitive $q$th root of unity $\zeta_q$. By the Mordell-Weil theorem, $E(K_q)$ is a finitely generated abelian group. The Birch--Swinnerton-Dyer conjecture predicts that its Mordell-Weil rank equals the analytic rank
\[
\rank_{\mathrm{an}}(E/K_q):=\ord_{s=\frac{1}{2}}L(E/K_q,s),
\]
where $L(E/K_q,s)$ denotes the Hasse--Weil $L$-function of the
elliptic curve $E$ over $K_q$, normalized so that its functional
equation is centered at $s=\frac{1}{2}$.
By the modularity theorem \cite{BCDT}, there exists a normalized newform $f\in S_2(\Gamma_{0}(N))$ with rational Fourier coefficients such that $L(E,s)=L(s,f)$. Artin formalism then gives 
\begin{equation*}
 L(E/K_q,s)=\prod_{\chi \pmod q}L(f\otimes\chi,s),   
\end{equation*}
where $\chi$ varies over Dirichlet characters mod $q$ and $L(f\otimes\chi,s)$ denotes the twist by $\chi$. Consequently,
\[
\rank_{an}(E/K_q)=\sum_{\chi \pmod q}\textrm{ord}_{s=1/2}L(f\otimes\chi,s).
\]
Since there are $\varphi(q)$ characters of the Galois group $\gal(K_q/\Q)$, and the order of vanishing of each twisted $L$-function at the central point $s=1/2$ is $O(\log q)$ (\cite[c.f. Theorem 5.8]{IK}), uniformly in $\chi$, we obtain the general bound $\rank_{\mathrm{an}}(E/K_q)\ll_{E}q\log q.$ Since only twists with vanishing central values contribute to this rank, a power-saving bound for the number of such characters, together with a logarithmic bound on individual vanishing orders, gives a power-saving improvement. This motivates our study of the non-vanishing of the twisted $L$-function $L(f\otimes \chi,s)$ at the central critical points in cyclotomic extensions of $\Q$.   


Assuming the Generalized Riemann Hypothesis,
Murty~\cite{Mu} obtained the bound  $ \operatorname{rank}_{\mathrm{an}}(E/K_q)\ll_{E} q$. Chinta subsequently established the first unconditional power-saving estimate  $ \rank_{\mathrm{an}}E/K_q\ll_{E,\varepsilon} q^{7/8+\varepsilon}$ for $\varepsilon > 0$ (see \cite{Ch}). Chinta's ingenious method of proof combines mollified Galois averages with an unbalanced approximate functional equation.  The key input in Chinta's work comes from Shimura's result, which says that $L(f\otimes \chi,1/2)\neq 0$ if and only if $L(f\otimes \chi^\sigma,1/2)\neq 0$ for every Dirichlet character $\chi$.  In particular, it is enough to show that 
\[ \Sigma_{\sigma \in \gal(\Q(\chi)/\Q) } L(f\otimes \chi^\sigma,1/2) \neq 0. \]
The original idea of using such a sum for proving non-vanishing is due to Rohrlich (\cite{Ro}). 
Chinta introduced a notion of a mollifying polynomial $M_X(s,\chi)$ and studied the term 

\begin{equation}\label{galoisav}
     \frac{1}{|\gal(\Q(\chi)/\Q)|}\Sigma_{\sigma \in \gal(\Q(\chi)/\Q) } L(f\otimes \chi^\sigma,1/2)M_X(1/2,\chi^\sigma)  = 1+ S_1 +S_2 + o(1).
\end{equation}
Here, $S_1$ and $S_2$ are the error terms arising from the original and dual sums, respectively, in the mollified approximate functional equation after Galois averaging (\cite[equation 7]{Ch}).
The resulting dual contribution $S_2$ is estimated by applying the Weil bound to the associated Kloosterman sums.
More recently, Dasgupta and Khan~\cite{DK} improved Chinta's estimate to $ \operatorname{rank}_{\mathrm{an}}(E/K_q)\ll_{E,\varepsilon} q^{45/52+\varepsilon}.$ The improvement comes from a sharper estimate for the dual contribution $S_2$, obtained through higher-moment estimates of the Kloosterman sum, which comes from the work of Fouvry-Ganguly-Kowalski-Michel~\cite{FGKM} for non-diagonal products of Kloosterman sums.

In this article, we prove a non-trivial power-saving bound for both $S_1$ and $S_2$. As a consequence we have our main result as follows: 
\begin{theorem}\label{main1}
Let $E/\mathbb{Q}$ be an  elliptic curve of conductor $N$, and let $K_q=\mathbb{Q}(\zeta_q)$, where $q$ is a prime satisfying $ (q,N)=1$.
Then, for every $\varepsilon>0$ we have 
$\rank_{an}(E/K_q)\ll_{E,\varepsilon}q^{7/10+\varepsilon}$.   
\end{theorem}

The above analytic-rank bound result follows from the following theorem, which proves the non-vanishing of the twisted $L$-function $L(f\otimes \chi,s)$ at the central critical points in cyclotomic extensions of $\Q$.
\begin{theorem}\label{main2}
Let $f$ be the weight-$2$ newform associated to an elliptic curve $E/\mathbb{Q}$ of conductor $N$. Let $q$ be a prime number satisfying $ (q,N)=1$. 
Let $\varepsilon>0$, and  $\chi$ be a  Dirichlet character modulo $q$ satisfying $\ord(\chi)> q^{7/10+\varepsilon}$.
Then, for all sufficiently large $q$ depending on $\varepsilon$ and $f$, $L\left(1/2,f\otimes\chi\right)\neq 0.$ 
\end{theorem}
To deduce Theorem \ref{main1} from Theorem \ref{main2}, note that the character group $\widehat{\left(\mathbb{Z}/q\mathbb{Z}\right)^{\times}}$ is cyclic of order $q-1$. For each divisor $t$ of $q-1$, there are exactly $\varphi(t)$ characters of order $t$. Therefore, for any $\mathcal{M}\geq 1$, 
\[
\#\{\chi:\ord(\chi)\leq \mathcal{M}\}=\sum_{\substack{t\mid q-1}, \   t\leq \mathcal{M}}\varphi(t)\leq \mathcal{M}\tau(q-1),
\]
where $\varphi$ and $\tau$ denote Euler's Totient function and the divisor function, respectively. Applying Theorem \ref{main2} with $\varepsilon/2$  and using the bound on the individual orders of vanishing, we obtain
\[
\rank_{\mathrm{an}}(E(K_q) \ll_{E,\varepsilon} q^{7/10+\varepsilon/2}\tau(q-1)\log q 
\ll_{E,\varepsilon} q^{7/10+\varepsilon}.
\]
This proves Theorem \ref{main1}.
For Theorem \ref{main2}, using Chinta's method of mollifying polynomials to approximate the functional equation, we express the Galois average of $L(f\otimes \chi,s) $ in terms of error terms $S_1$ and $S_2$ as in equation  \eqref{galoisav}. We show that both error terms $S_1$ and $S_2$ are $o(1)$ as $q\to\infty$. Furthermore, the improvement in our result for the power-saving bound comes from a non-trivial improvement in the estimates of both the error terms $S_1$ and $S_2$. Whereas in the previous works of Chinta and Dasgupta-Khan, only the trivial bounds for $S_1$ were considered.  In the earlier works, the estimation of $S_1$ relies on
bounds for the Galois average $\chi_{\mathrm{av}}(n)$ (see \eqref{gal avg}) over a full period modulo $q$. In the present work, we refine this approach by exploiting the distribution of these averages over
shorter intervals. More precisely, we divide the range $X<n\leq q$ into two subranges $X<n\leq T$ and $T<n\leq q$, for a suitably chosen $T$.
The main input in the estimation of the first subrange is Lemma \ref{key lemma S1}, which provides a family of bounds for the Galois averages over short intervals. By allowing the parameter $T$ in this lemma to vary with the length of the dyadic interval, we are able to remove the lower-bound restriction on the exponent of the mollifier arising from using the full period $1$ to $q$. This also gives greater flexibility in the choice of the length of the mollifier.

For the estimation of $S_2$, we use the observation
that the weighted Galois average
$\widetilde{\chi}_{\mathrm{av}}$, defined in
\eqref{gal avg}, is constant on the cosets of
$\ker(\chi)$. More precisely, $\widetilde{\chi}_{\mathrm{av}}(vk)
=\widetilde{\chi}_{\mathrm{av}}(v)$ for $ k\in\ker(\chi).$
For each coset $D=v\ker(\chi)$ in
$\gal(K_q/\Q)/\ker(\chi)$, we define
$F(D)=\widetilde{\chi}_{\mathrm{av}}(v)$.
Let $N(D)$ denote the number of pairs $(m,n)$
in prescribed ranges satisfying
$n\overline{m}\in D$ (see \eqref{ND def}).
Two successive applications of the Cauchy--Schwarz
inequality then reduce the estimation of $S_2$
to bounding the second moment of $N(D)$ and
the fourth moment of $F(D)$.
To estimate the second moment of $N(D)$, we use
results of Cilleruelo and Garaev \cite{CG} on
product sets of rational numbers and the counting
of reduced fractions satisfying congruence conditions
(see Lemmas \ref{JT bound} and \ref{ND estimate}).
In the range relevant to our application, this
gives a bound for the second moment of $N(D)$
which, up to a factor of $q^\varepsilon$, is of
the same order as the diagonal contribution.
The fourth moment of $F(D)$ is bounded using
a moment estimate for Kloosterman sums due to
Dasgupta and Khan (see Lemma \ref{Fourth moments estimate}).
Combining these estimates for $S_2$ with the
refined estimate for $S_1$, we obtain the
exponent $7/10$ in Theorem \ref{main2}.

As an important application, on the algebraic side, we have the following result giving a non-trivial power-saving bound on the Mordell-Weil rank of $E(K_q)$. The Mordell–Weil rank bound is obtained independently of the Birch–Swinnerton-Dyer conjecture.

\begin{theorem}\label{main3}
Let $E/\mathbb{Q}$ be a fixed elliptic curve of conductor $N$, and let $K=\mathbb{Q}(\zeta_q)$, where $q$ is a prime satisfying $(q,N)=1$.
Then, for every $\varepsilon>0$ we have 
$\rank E(K_q)\ll_{E,\varepsilon}q^{7/10+\varepsilon}$.   
\end{theorem}

To obtain a corresponding bound for the Mordell–Weil rank, we combine the non-vanishing theorem with a deep result of Kato on the rank-zero case of the Bloch–Kato conjecture for Dirichlet twists. A further ingredient is required to bound the contribution in $E(K_q)$ from the character components for which non-vanishing is not known. We obtain such a bound by studying Selmer groups over cyclotomic subextensions, using estimates for units and class groups across families of number fields with varying degrees and discriminants. The size of the class group is estimated using classical Minkowski bounds (see Proposition \ref{CLbound}, Lemma \ref{pCLbound} and Theorem \ref{Selbound} below). This provides an algebraic analogue of the general bound $\rank_{\mathrm{an}}(E/K_q)\ll_{E}q\log q$.   Note that the earlier results of Chinta and Dasgupta-Khan were for the growth of analytic rank in cyclotomic fields. We emphasise that, in this article, we prove bounds on both the analytic and Mordell-Weil ranks.

\subsection{Notation and preliminaries}
Let $\chi : \gal(K_q/\Q) \lra \C^\times$ be a Dirichlet character.  Fix a generator $\zeta_q\in \mu_q$, where $\mu_q$ denotes the group of $q$-th roots of unity. Let $\F_q$ denote the field $\Z/q\Z$.  We identify $\gal(K_q/\Q)$ with  $(\Z/q\Z)^\times \cong \F_q^\times$ via the correspondence $\sigma \mapsto  n$ for  $\sigma(\zeta_q)=\zeta_q^n$. Let $d$ denote the cardinality of $\ker(\chi)$.

Let $a$ and $b$  be real numbers such that $0<2b<a<1$. Put 
 $X= q^b$, $Y=q^a$ and write $d= q^\gamma$.  Throughout this article, we use the following notation and assume that $0\leq \gamma < 1/3$.   Let 
\begin{equation*}
 f(z)=\sum_{n\ge1}b_ne^{2\pi inz} =  \sum_{n\ge1} \lambda_f(n) \sqrt{n}e^{2\pi inz}. 
\end{equation*}
be the Fourier expansion of $f$, where $b_n$ and
$\lambda_f(n)=b_n/\sqrt{n}$ denote the Fourier
coefficients and the normalised Fourier coefficients,
respectively. By Deligne's bound, we have
$\lambda_f(n)\ll\tau(n)$, where $\tau(n)$ denotes
the number of positive divisors of $n$. 
The $L$-function $ L(s,f\otimes\psi)$ of $f$ twisted by a Dirichlet character $\psi$ is defined as 
\begin{equation*}
 L(s,f\otimes\psi)=\sum_{n\ge1}\lambda_f(n)\psi(n)n^{-s} = \prod_p \left( 1 - \frac{\alpha_p \psi(p)}{p^s}\right)^{-1} \left( 1 - \frac{\beta_p \psi(p)}{p^s}\right)^{-1}.
\end{equation*}
for $ \Re (s) >1$, where  $ \alpha_p$ and $ \beta_p$ denote the local Euler-factor parameters associated with f and satisfy $\alpha_p+\beta_p=\lambda_f(p)$. For a prime $p\nmid N$, we have $|\alpha_p|=|\beta_p|=1$; for a prime $p\mid N$, we have $|\alpha_p|\leq 1$ and $\beta_p=0$.  When $\psi$ is the trivial character, $L(s,f\otimes \psi) $ is denoted by $ L(s,f)$.
The inverted $L$-series for $L(s,f\otimes\chi)$ is given by   
\[L(s,f\otimes\chi)^{-1}=\prod_p\left(1-\frac{\alpha_p\chi(p)}{p^s}\right)\left(1-\frac{\beta_p\chi(p)}{p^s}\right)=\sum_{m=1}^{\infty}\frac{c_m\chi(m)}{m^s}.\]
The mollifier polynomial (see Chinta~\cite{Ch}) of length $X$ is defined as
\begin{equation*}
    M_X(s,\chi) := \sum_{m\leq X} \frac{c_m\chi(m)}{m^s}. 
\end{equation*}
For $\Re(s)>1$, the mollifying polynomial satisfies the relation
\begin{equation*}
L(s,f\otimes\chi)M_X(s,\chi)=1+\sum_{n>X}\frac{a_n\chi(n)}{n^s} ; \qquad a_n=\sum_{d\mid n,d\le X}\lambda_f (n/d) c (d).
\end{equation*}
In particular, $a_1=1$ and $a_n=0$ for $1<n\leq X$. Moreover, $a_n=O(\tau(n)^{3})$ for $n>X$, where $\tau(n)$ denotes the number of positive divisors of n.
Consider the following approximate functional equation for the mollified central value at $s=\frac{1}{2}$ (see \cite[section-3,Eq.~(7)]{Ch})
\begin{align*}
L\left(\frac{1}{2},f\otimes\chi\right)M_X\left(\frac{1}{2},\chi\right)&=\sum_{n\geq 1}\frac{a_n\chi(n)}{\sqrt{n}}\exp\left(-\frac{2\pi n}{qY\sqrt{N}}\right)\\&\quad+w_\chi\sum_{n\geq 1}\sum_{1\leq m\leq X}\frac{\lambda_f(n)c_m\overline\chi(n)\chi(m)}{\sqrt{nm}}\exp\left(-\frac{2\pi nY}{mq\sqrt{N}}\right). 
\end{align*}
Define the Galois averages of the characters as 
\begin{equation}\label{gal avg}
\chi_{\mathrm{av}}(n)=\frac{1}{\lvert G\rvert}\sum_{\sigma\in G}\chi^\sigma (n),\qquad
 \widetilde{\chi}_{\mathrm{av}}(n)=\frac{1}{\lvert G\rvert}\sum_{\sigma\in G}w_{\chi^\sigma}\overline{\chi^\sigma} (n).    
\end{equation}

Averaging  the mollified central value over the Galois group $G$, as in \cite[section-3,Eq.~(8)]{Ch}, we get 
\begin{equation*}
 \frac{1}{\lvert G \rvert}\sum_{\sigma\in G}L(\frac{1}{2},f\otimes\chi^\sigma)M_X(\frac{1}{2},\chi^\sigma)=\exp\left(-\frac{2\pi}{qY\sqrt{N}}\right)+S_1+S_2 = 1+S_1+S_2 + O(1/q).
\end{equation*}
where $G=\operatorname{Gal}(\mathbb{Q}(\chi)/\mathbb{Q})$ and 
\begin{equation}\label{S1S2}
\begin{aligned}
 S_1&=\sum_{n\geq X}\frac{a_n\chi_{\mathrm{av}}(n)}{\sqrt{n}}\exp\left(-\frac{2\pi n}{qY\sqrt{N}}\right),\\ S_2&=\sum_{n\geq 1}\sum_{1\leq m\leq X}\frac{\lambda_f(n)c_m}{\sqrt{nm}}\exp\left(-\frac{2\pi nY}{mq\sqrt{N}}\right)\widetilde{\chi}_{\mathrm{av}}(n\overline{m}).
 \end{aligned}   
\end{equation}
We recall the following lemma from \cite[Proposition 1]{Ch} and \cite[Lemma 2.2]{DK}.
 \begin{lemma} \label{chi evaluation}
 Let $S(r, n; q)$ denote the Kloosterman sum modulo $q$. We have
 \begin{align*}
     \chi_{\mathrm{av}}(n) =  \frac{\mu (\ord (n^d))}{\phi (\ord (n^d))},  \ \ \ \ \  \widetilde{\chi}_{\mathrm{av}}(n) = \frac{\varepsilon(f)}{q} \sum_{ r pmod q} \chi_{\mathrm{av}}(rN) S(r, n; q) \qquad \text{  for $(n,q)=1$  and    }
 \end{align*} 
 \begin{align*}
     q^{- \varepsilon } d \ll_\varepsilon \sum_{r \pmod q} | \chi_{\mathrm{av}}(r) | \ll q^{ \varepsilon } d. 
 \end{align*}
 Here $\mu$ denotes the M\"obius function and $\phi$ denotes the Euler totient function. 
 \qed    
 \end{lemma}
 \section{Bound for analytic ranks}
 In this section we prove our first main result giving an improved  bound for the analytic rank of elliptic curve $E$ over $K_q$ as $q\lra \infty$. 
\subsection{Estimation for \texorpdfstring{$S_1$}{S1}}
 For a real number $H$, define
\begin{equation*} 
    M(H)=\sum_{1\leq n\leq H}|\chi_{\mathrm{av}}(n)|,
\end{equation*}
For $t\mid q-1$, put $\mathcal{B}_t (H)= \{1\leq n\leq H:\ord_{\mathbb{F}_q^{\times}}(n^{d})=t\}$ . 
We shall use this set $\mathcal{B}_t (H)$ for estimating $M(H)$. 
We shall prove the following key lemma, which will be crucially used in the estimation of the error term $S_1$.  

\begin{lemma} \label{key lemma S1}
    Let $r\geq2$ be an integer and $\varepsilon>0$. For $t\mid \frac{q-1}{d}$, and $1<H<q$,  we have 
\begin{align*}
|\mathcal{B}_t(H)|  \ll_{r,\varepsilon}d^{1/r}\,t^{1/r}\,q^{\varepsilon}\left(1+\frac{H^{r}} {q}\right), \ \ \ \ \textrm{and } \ \ M(H)\ll_{r, \varepsilon}q^{\varepsilon} \left(d^{1/r}+\left(\frac{d}{q}\right)^{1/r}H\right).
\end{align*}
\end{lemma}
\begin{proof}
  Let $ G_{dt}=\left\{x\in\mathbb{F}_q^{\times}:x^{dt}\equiv1\pmod{q}\right\}.$ Since $\mathbb{F}_q^{\times}$ is a cyclic group of order $q-1$ and $dt\mid q-1$, the set $G_{dt}$ is a subgroup of order $dt$. Put $  \mathcal{P}_t := \{  1 \leq P \leq H^r : P^{dt} \equiv 1 (\textrm{mod } q)\}. $ Note that $\mathcal{B}_t(H)^r= \sqcup_{P\in \mathcal{P}_t} \{ (n_1,n_2,\cdots n_r)\in  \mathcal{B}_t(H)^r | n_1n_2\cdots n_r=P \}$. Hence, 
  \[ |\mathcal{B}_t(H)|^r= \sum_{P\in\mathcal{P}_t} \# \left\{(n_1,\ldots,n_r)\in\mathcal{B}_t (H)^r :n_1\cdots n_r=P\right\}  \leq\sum_{P\in\mathcal{P}_t} \tau_r(P) \ll_{r,\varepsilon} q^\varepsilon\#\mathcal{P}_t, \]
  where $\tau_r(n):=\sum_{n_1n_2\cdots n_r=n}1 $ denotes the $r$-fold divisor of $n$.
  For each $a\in G_{dt}$, define $ N_a:=\#\left\{P\in\mathcal{P}_t: P\equiv a\pmod q\right\}.$ Since the residue classes belonging to $G_{dt}$ partition
$\mathcal{P}_t$, we have $  \#\mathcal{P}_t=\sum_{a\in G_{dt}}N_a.$ Moreover, every residue class modulo $q$ contains at most $1+H^r/q$ positive integers not exceeding $H^r$.  Therefore, $ N_a\leq 1+H^r/q.$ Since $|G_{dt}|=dt$, we obtain $\#\mathcal{P}_t \leq dt\left(1+ H^r/q\right)$ and hence 
\[ |\mathcal{B}_t(H)| \ll_{r,\varepsilon}
q^\varepsilon d^{1/r}t^{1/r} \left(1+\frac{H^r}{q}\right)^{1/r}. \]
This proves the estimate for $|\mathcal{B}_t(H)|$. Using  Lemma \ref{chi evaluation}, we have
\begin{align*}
    M(H) & =\sum_{1\leq n\leq H}|\chi_{\mathrm{av}}(n)| = \sum_{\substack{1\leq n\leq H\\
\ord(n^d)=t}} \frac{\mu^2(t)}{\varphi(t)} = \sum_{t\mid \frac{q-1}{d}}\frac{\mu^2(t)}{\varphi(t)} \sum_{\substack{1\leq n\leq H\\ \ord(n^d)=t}}1
= \sum_{t\mid \frac{q-1}{d}}\frac{\mu^2(t)}{\varphi(t)}|\mathcal{B}_t(H)|  \\ 
& \ll_{r,\varepsilon} q^\varepsilon d^{1/r} \left(1+\frac{H}{q^{1/r}}\right) \sum_{t\mid \frac{q-1}{d}}\frac{\mu^2(t)t^{1/r}}{\varphi(t)} \ll_{r,\varepsilon}q^\varepsilon
\left(d^{1/r}+H\left(\frac{d}{q}\right)^{1/r}\right).
\end{align*}
  
\end{proof}

Let $X<T<q$ be a real number. We split the sum over  integers $ X < n <\infty$ into three parts: $ I_1:= \{n:   X < n \leqslant T \}$, $ I_2:= \{ n:  T < n \leqslant q \}$ and $ I_3:= \{ n:  q < n < \infty \}$. We shall choose an appropriate value of $T$ for our application towards the end. We denote $ S_1=S_{1,1}+S_{1,2}+S_{1,3},$ where  $S_{1,i}$ is the sum restricted to the intervals $I_i$, for $ i= 1, 2 , 3$. 
Applying the Abel summation formula, using the bound $a(n)\ll n^\varepsilon$ and substituting the bound for $M(H)$ from Lemma \ref{key lemma S1}, we obtain 
\begin{align*}
    S_{1,1} \ll  q^\epsilon \sum_{X<n\leq T}\frac{|\chi_{\mathrm{av}}(n)|}{\sqrt{n}}  \ll_{\varepsilon,r} q^{\varepsilon}\left(\frac{d^{1/r}}{\sqrt{X}}+\sqrt{T}\left(\frac{d}{q}\right)^{1/r}\right).
\end{align*} Using Lemma \ref{chi evaluation}, we get
\begin{align*}
    S_{1,2 } \ll  q^\epsilon  \sum_{T<n\leq q}\frac{|\chi_{\mathrm{av}}(n)|}{\sqrt{n}}  \ll \frac{q^{\varepsilon} }{\sqrt{T}} \sum_{1 \leqslant n\leq q} |\chi_{\mathrm{av}}(n)| \ll_{\varepsilon}\frac{q^{\varepsilon}d}{\sqrt{T}}.
\end{align*}

We now consider the final sum over $I_3$. For $n>q$, we introduce the following blocks  $ B_j=\{\,n\in \mathbb{N}:jq<n\leq(j+1)q\,\},$ where $j\geq 1$.  Since each block has length $q$, applying the third part of Lemma \ref{chi evaluation} on $B_j$, we get
\begin{align*}
    S_{1, 3 } & \ll   \sum_{j= 1}^\infty \sum_{ n \in  B_j} \frac{|a_n|\chi_{\mathrm{av}}(n)|}{\sqrt{n}} \exp\left(-\frac{2\pi\,n}{qY\sqrt{N}}\right) \ll  q^{\epsilon-1/2} \sum_{j= 1}^\infty \frac{j^\epsilon}{ \sqrt{j}} \exp\left(-\frac{2\pi\,j }{Y\sqrt{N}}\right) \sum_{ n \in  B_j} |\chi_{\mathrm{av}}(n)| \\
    & \ll q^{\epsilon - 1/2} d \sum_{j= 1}^\infty \frac{j^\epsilon}{ \sqrt{j}} \exp\left(-\frac{2\pi\,j }{Y\sqrt{N}}\right) \ll_{\varepsilon} q^\varepsilon d\sqrt{\frac{Y}{q}}.  
\end{align*}

Combining the estimates for the three ranges, we obtain 
\begin{equation*} 
|S_1|\ll_{\varepsilon,r}q^{\varepsilon}\left(\frac{d^{1/r}}{\sqrt{X}}+\sqrt{T}\left(\frac{d}{q}\right)^{1/r}+\frac{d}{\sqrt{T}}+d\sqrt{\frac{Y}{q}}\right).
\end{equation*}
Now choose $T=d^{1-1/r}q^{1/r}$.
Recall $X=q^b$, $Y=q^a$ and $ d = q^\gamma$. We get $ T = q^{u_r}$ where $ u_r = \gamma + (1 - \gamma)/r$
\begin{equation}\label{S1 bound}
|S_1|\ll q^{\varepsilon}\left(q^{\gamma/r\,-b/2}+q^{\left((r+1)\gamma\,-1\right)/2r}+q^{\gamma\,+\left(a-1\right)/2}\right).    
\end{equation}
Consequently, for sufficiently small $\varepsilon>0$, we have $S_1=o(1)$ as $q\to\infty$, provided that
\[
\frac{2\gamma}{r}<b<u_r,\quad \gamma<\frac{1}{r+1},\quad a<1-2\gamma.
\]
Since $r\geq2$, the condition requires $1/(r+1)\leq 1/3$. Moreover,  $ u_r := \gamma + (1 - \gamma)/r \leq (1 + \gamma)/2:= \alpha$ To remove the lower bound on $b$, we allow $r$ to vary with the dyadic interval. This gives the following refinement.   
\begin{proposition}
 Let $0\leq \gamma<1/3$ and $0<2b<a<1$, with $0<b<\alpha<2/3$. Suppose that $d=q^{\gamma}$, $X=q^{b}$, $Y=q^{a}$. Then, for every $\varepsilon>0$,
 \begin{equation}\label{eq:8}
  |S_1|\ll q^{\varepsilon}\left(q^{-\beta}+ q^{\gamma\,+(a-1)/2}\right),   \ \ \ \  \beta:=\frac{b(1-3\gamma)}{4(1+\gamma)}>0
 \end{equation}

\end{proposition}
\begin{proof}
Put $T=q^{\alpha}$. Since $\alpha<2/3$, we have $T<q/2$ for sufficiently large $q$. Partition the range $X<n\leq T$ into $J=O(\log q)$ dyadic blocks of the form $H_j<n<2H^j$,
where 
$H_j=2^jX=q^{h_j}$ for $0\leq j<J$ and $H_J=T$. It suffices to bound the contribution of each block uniformly in $j$. Fix a dyadic block $B=\{n\in\mathbb{N}:H<n\leq2H,n\leq T\}$, where $H=q^{h}$ and $b\leq h \leq\alpha$. We next estimate $S_{1,B}$, where
\[
S_{1,B}=\sum_{n\in B}\frac{a_n\chi_{\mathrm{av}}(n)}{\sqrt{n}}\exp\left(-\frac{2\,\pi\, \ n}{qY\sqrt{N}}\right) \ll  H^{\varepsilon-1/2} \sum_{H<n\leq 2H}\left|\chi_{\mathrm{av}}(n)\right|  \ll q^{\varepsilon}\left(q^{\gamma/r\,-h/2}+q^{h/2+\left(\gamma-1\right)/r}\right). 
\]

We get  $S_{1,B}=o(1)$ provided that  $2\gamma<rh<2(1-\gamma)$.  Let $r\geq 2$ be the least  integer such that  $rh\geq\alpha$. Since $b\leq h\leq\alpha$, it follows that $\alpha\leq rh\leq2\alpha, $ and $ r\leq 2\alpha/ h \leq 2\alpha/b = (1+ \gamma)/b $.  Since $r\leq(1+\gamma)/b$, the possible values of $r$ form a finite set that depends only on $\gamma$ and $b$. We deduce that 
\[
\frac{\gamma}{r}-\frac{h}{2}\leq-\beta,\quad \frac{h}{2}+\frac{\gamma-1}{r}\leq-\beta.
\]

Each dyadic block contributes $O(q^{-\beta+\varepsilon})$, so summing over $O(\log q)$  dyadic blocks, we obtain $ S_{1,1}\ll q^{\varepsilon-\beta}. $ For the range $T<n\leq q$, it follows from $(5)$ that  $ S_{1,2}\ll q^{\varepsilon} d/\sqrt{T}\leq q^{\varepsilon+\gamma-\alpha/2}\leq q^{\varepsilon-(1-3\gamma)/4}\leq q^{\varepsilon-\beta}. $ Combining the above with the bounds for $S_{1,3}$, we obtain 
\begin{equation}\label{S1 final bound}
 S_1\ll q^{\varepsilon}\left(q^{-\beta}+q^{\gamma+(a-1)/2}\right).   \end{equation}
\end{proof}

\subsection{Estimation for \texorpdfstring{$S_2$}{S2}}
   The weighted Galois average $\widetilde{\chi}_{\mathrm{av}}$ remains constant on the cosets of the kernel of $\chi$ via the identification of $\gal(K_q/\Q)$ with $(\Z/q\Z)^\times$. This allows us to divide the estimation of $S_2$ in terms of cosets of $\ker(\chi)$.  Fix $0<\varepsilon<a-2b-\gamma$ and recall the conditions   $0 < 2b+\gamma<a<1$. We now split the sums over $ m$ and $n$ into the dyadic blocks $ U/2<n\leq U $ and $ V/2<m\leq V,$ where $U$ and $V$ satisfy $1\leq U\leq q^{1+\varepsilon}X/Y$ and $1\leq V\leq X$ respectively. We have 
  \begin{align} \label{S2 second last bound}
    S_2&\ll\big|\sum_{1\leq m\leq X}  \ \ \sum_{\substack{
1\leq n\leq q^{1+\varepsilon}X/Y}}\frac{\lambda_f(n)c_m}{\sqrt{nm}}\exp\left(-\frac{2\pi\,nY}{mq\sqrt{N}}\right)\widetilde{\chi}_{\mathrm{av}}(n\overline{m})\big|+O(q^{-A}) \notag\\
&\ll q^\varepsilon \sup_{U, V} \frac{1}{\sqrt{UV}} \sum_{V/2<m\leq V} \ \sum_{ U/2<n\leq U} | \widetilde{\chi}_{\mathrm{av}}(n\overline{m})| \ll q^\varepsilon \sup_{U, V} \frac{1}{\sqrt{UV}} \sum_{m\leq V} \ \sum_{ n\leq U} | \widetilde{\chi}_{\mathrm{av}}(n\overline{m})| 
\end{align}
The second inequality is obtained by using the Deligne bound $\lambda_f(n)\ll n^\epsilon$, $c_m\ll m^\epsilon$,  $U/2< n$ and $V/2< m$. 
Since $m, n<q$, the integers $n$ and $m$ in the above expression \eqref{S2 second last bound} are non-zero modulo $q$. 
Further, since Galois conjugates of $\chi$ are trivial on $\ker(\chi)$, we have $\chi^{\sigma}(uk)=\chi^{\sigma}(u)$ for every $\sigma\in G, u\in\left(\mathbb{Z}/q\mathbb{Z}\right)^{\times}$ and $k\in \ker(\chi)$. Hence, we get $\widetilde{\chi}_{\mathrm{av}}(vk)=\widetilde{\chi}_{\mathrm{av}}(v)$. 
In particular, $\widetilde{\chi}_{\mathrm{av}}$ is constant on each coset of $\ker(\chi)$. 
For each  coset $D\in\left(\mathbb{Z}/q\mathbb{Z}\right)^{\times}/\ker(\chi)$ of $\ker(\chi)$, define $F(D)=\widetilde{\chi}_{\mathrm{av}}(v), $ for $  D = v \ker(\chi)$. Let
\begin{equation} \label{ND def}
 N_D=\#\left\{(n,m)\in\mathbb{Z}^{2}_{>0}:n\leq U, \ m\leq V, \ n\overline{m}\in D\right\}.   
\end{equation} 

Let 
\begin{equation}\label{TUV}
 T(U,V)=\sum_{1\leq n\leq U}\sum_{1\leq m\leq V}\left|\widetilde{\chi}_{\mathrm{av}}(n\overline{m})\right| =\sum_{D}N_D|F(D)|,
\end{equation} 
 where $D$ runs over cosets of $\ker(\chi)$. Note that $ \sum_{D}N_D\leq UV.$  Applying the Cauchy-Schwarz inequality twice and substituting the bounds from Lemma \ref{ND estimate} and Lemma \ref{Fourth moments estimate} proved below,  we obtain  

\begin{align*}
    T^{2}(U, V)&\leq\left(\sum_{D}N_D\right)\left(\sum_{D}N_D|F(D)|^{2}\right) \leq UV\left(\sum_{D}N_D^{2}\right)^{1/2}\left(\sum_{D}|F(D)|^{4}\right)^{1/2}\\
\implies T(U, V)&\leq (UV)^{1/2}\left(\sum_{D}N_D^{2}\right)^{1/4}\left(\sum_{D}|F(D)|^{4}\right)^{1/4} \ll_\varepsilon (UV)^{3/4}q^{\varepsilon}\left(\frac{d^{1/4}}{q^{1/4}}+\frac{d^{3/4}}{q^{3/8}}\right).
\end{align*}
Substituting the bound of $ T(U, V)$ in equation \eqref{S2 second last bound}, we obtain 

\begin{align}\label{S2 final bound}
    |S_2|\ll_{\varepsilon}q^{\varepsilon}\left(\frac{d^{1/4}X^{1/2}}{Y^{1/4}}+\frac{d^{3/4}X^{1/2}}{q^{1/8}Y^{1/4}}\right) \ll q^{\varepsilon}\left(q^{(2b+\gamma-a)/4}+q^{(2b+3\gamma-a)/4-1/8}\right). 
\end{align}

\subsection{Proof of the Theorem \ref{main2}}
From equations \eqref{S1 final bound} and \eqref{S2 final bound}, we have 
\begin{align*}
\left|S_1\right|\ll_{\varepsilon}q^{\varepsilon}\left(q^{-\beta}+q^{\gamma+(a-1)/2}\right) \ \  \textrm{and } \left|S_2\right|\ll_{\varepsilon}q^{\varepsilon}\left(q^{(2b+\gamma-a)/4}+q^{(2b+3\gamma-a)/4-1/8}\right), \ \ \beta=\frac{b(1-3\gamma)}{4(1+\gamma)}>0.
\end{align*}

We want to optimize   $\gamma>0$  so that  $ \gamma < (1-a)/2$, $ \gamma < a - 2 b$, $2b+3\gamma-a<1/2$ and $ \gamma < 1/3$, where $0<2b<a<1$. Combining  $ \gamma < (1-a)/2$ and $2b+3\gamma-a<1/2$ we get $\gamma < 3/10-2b/5$. Since $b>0$ is arbitrary, we can choose $b=100 \varepsilon$. For $2b+3\gamma-a<1/2$, we choose $a=2/5$. With this choice of $a$ and $b$, we get $ \gamma < 3/10 - 100 \varepsilon$. Since $\varepsilon>0$ is arbitrary, we get $ \gamma < 3/10 $.


\subsection{Some useful lemmas}
For $1\leq T<q$, let $ J(T)=\#\left\{(u,v)\in \mathbb{Z}^{2}_{>0}:u,v\leq T \ ,(u,v)=1, \ u\overline{v}\in  \ker (\chi) \right\}$.  Recall $ d= | \ker (\chi)|$.   We first prove the following upper bound for $J(T)$. 
\begin{lemma} \label{JT bound}
 Suppose that $d\leq q^{1/3}$ and $1\leq T<q$. Then, for every $\varepsilon>0$, we have 
 \[
 J(T)\ll_{\varepsilon}q^{\varepsilon}\left(T+\frac{dT^{2}}{q}\right).
 \]
\end{lemma}

\begin{proof}
     Fix $\varepsilon>0$, and let $\mathcal{A}$ be the set of fractions $u/v$ arising from the pairs $(u,v)$ counted by $J(T)$. Since $(u,v)=1$, it follows that  $\left|\mathcal{A}\right|=J(T)$. For an integer $r>0$, let 
$\mathcal{A}^{(r)}$ denote the r-fold product set of $\mathcal{A}$ defined by $\mathcal{A}^{(r)} := \{ a_1\cdots a_r | a_i \in \mathcal{A}  \} $ as in \cite[Section 2]{CG}.
Now using \cite[Lemma 1, p.~480]{CG}, we get that  
\begin{align*}
  J(T)^{r}\ll \exp\left( C(r)\frac{\log T}{\sqrt{\log \log T}} \right)  \left|\mathcal{A}^{(r)}\right| \ll_{\varepsilon,r}T^{\varepsilon}\left|\mathcal{A}^{(r)}\right|.
\end{align*}
Since $ \ker (\chi)$ is a multiplicative subgroup, we have 
\begin{align*}
    \mathcal{A}^{(r)} \subseteq \left\lbrace  \frac{a}{b}: 1 \leq a, b  \leqslant T^r, \ (ab, q) = 1, \ (a, b) = 1,  \ a \overline{b} \in  \ker (\chi) \right\rbrace. 
\end{align*} For each fixed  $ k \in \ker (\chi)$, using   \cite[Lemma 2]{CG}, we get 
\begin{align*}
     \# \left\lbrace  (a, b): 1 \leq a, b  \leqslant T^r, \ (ab, q) = 1, \ (a, b) = 1,  \ a = k b \mod q \right\rbrace \ll 1+ T^{2r}/q. 
\end{align*} 
Summing over the elements $ k \in \ker(\chi)$, we get 
\begin{align} \label{JT general bound}
    \left|\mathcal{A}^{(r)}\right|\ll d\left(1+\frac{T^{2r}}{q}\right) \Rightarrow J(T)\ll_{\varepsilon,r}T^{\varepsilon/r}d^{1/r}\left(1+\frac{T^{2}}{q^{1/r}}\right).
\end{align} 
Now we consider three cases  depending on  size of $ T$. In the first case, if $ T \geq d$, then taking $ r= 1$ in equation \eqref{JT general bound},  we get $J(T)\ll d\left(1+T^{2}/{q}\right)\leq \left(T+dT^{2}/q\right)$. 
In the second case when $ T \leq q^\varepsilon$, the trivial bound $J(T)\leq T^{2}$ gives $J(T)\leq T^{2}\leq q^{\varepsilon}T$. Now, we consider the third case when $q^{\varepsilon}<T< d$. 
Let $ r \geqslant 2$ be the least positive integer such that $ T^{r-1} < d \leqslant T^r$. We have $ q^{\varepsilon (r-1)} < T^{r-1} < d \leqslant q^{1/3}$ by our choice of $d$, we get $r<1+1/(3\varepsilon)$. Furthermore $d\leq T^{r}<dT<d^2\leq q/d$, where the last inequality follows from $ d^3 \leqslant q$. We deduce that  $d^{1/r}\leq T$ and $d^{1/r}T^{2}q^{-1/r} = T (d T^r/q)^{1/r}\leq T$.  Substituting these two inequalities in equation \eqref{JT general bound}, we get 
\begin{align*}
    J(T) \ll_{\varepsilon,r} T^{\varepsilon/r} \left(d^{1/r} +d^{1/r}\frac{T^2}{q^{1/r}}\right)\ll_{\varepsilon,r}  T^{1+\varepsilon/r} \ll_{\varepsilon,r} q^\varepsilon T.
\end{align*}

\end{proof}

Using this lemma, we prove the second moment bound for $N_D$ defined in \eqref{ND def}. 

\begin{lemma}\label{ND estimate}
Let $U,V\geq 1$ with $P=UV<q$. Let $ N(D)$ be as defined in equation \eqref{ND def}. Then, for every $\varepsilon>0$,     \[
\sum_{D}N_D^{2}\ll_{\varepsilon}q^{\varepsilon}\left(P+\frac{dP^{2}}{q}\right).
\]
\end{lemma}

\begin{proof}

We estimate the above second moment by reducing the problem to counting reduced fractions of bounded height. Using the definition of $N_D$ from equation \eqref{ND def}, we get
\begin{align*}
    \sum_{D}N_D^{2} = \sum_D  \  \  \ \sum_{\substack{1 \leqslant n_1, \ n_2 \leqslant U, \ 1 \leqslant m_1, \ m_2 \leqslant V, \ n_1 \overline{m_1} \in D, \  \ n_2 \overline{m_2} \in D }} 1. 
\end{align*}
Since $ U,V\leq P<q$, all the integers appearing in the above summation are invertible modulo $q$. Moreover, $ \ n_1 \overline{m_1}$ and $ n_2 \overline{m_2} $ belong to the same coset of $ \ker (\chi) $ if and only if $\left(n_1m_2\overline{n_2m_1}\right)\in \ker (\chi)$. Since the multiplicative cosets of  $ \ker (\chi)$ form a partition of \(\mathbb F_q^\times\), each quadruple satisfying the above condition is counted exactly once in the outer summation. Consequently, we obtain

\begin{align*}
    \sum_{D}N_D^{2} =   \sum_{\substack{1 \leqslant n_1, \ n_2 \leqslant U, \ 1 \leqslant m_1, \ m_2 \leqslant V, \ n_1m_2\overline{n_2m_1} \in  \ker (\chi) }} 1. 
\end{align*}
We now reduce the problem to counting reduced fractions of bounded height.  Let $g=\gcd(n_1\,m_2, \ n_2\,m_1)  \leq P <q$. We write $ n_1m_2=g\,u,$ $ n_2m_1=g\,v$, with  $(u,v)=1$ and $ 1 \leqslant u,v\leq P/g .$  We have $ u \overline{v} \in \ker(\chi)$. Thus, for each fixed $g$, the number of admissible coprime pairs  $ (u, v)$ is at most $ J(P/g)$. Also, for each fixed triple $(g,u,v)$, the number of corresponding quadruples  $ (n_1,m_1,n_2,m_2)$ is at most $\tau(gu) \tau(gv) \ll (gu gv)^\varepsilon \ll P^\varepsilon \ll q^\varepsilon $. Hence, we get
\begin{align*}
\sum_{D}N^{2}_D \ll_{\varepsilon} q^{\varepsilon}\sum_{g\,\leq P}J(P/g) \ll_{\varepsilon} q^{\varepsilon} \sum_{g\,\leq P}\left(\frac{P}{g}+\frac{dP^{2}}{q\,g^{2}}\right) \ll q^{\varepsilon}\left(P+\frac{dP^{2}}{q}\right).
 \end{align*}
\end{proof}

Recall that  for each coset  $D\in\left(\mathbb{Z}/q\mathbb{Z}\right)^{\times}/ \ker(\chi)$, we define $F(D)=\widetilde{\chi}_{\mathrm{av}}(v), $ for  $  D = v \ker(\chi)$. We now prove an upper bound for the fourth moment of $ F(D)$. 
\begin{lemma}\label{Fourth moments estimate}

For every $\varepsilon>0$, we have
\[
\left(\sum_{D}|F(D)|^{4}\right)\ll_{\varepsilon}q^{\varepsilon}\left(\frac{d}{q}+\frac{d^{3}}{q^{3/2}}\right).
\]
\end{lemma}
\begin{proof}
 Let $z_r=\chi_{\mathrm{av}}(rN)$ for $1\leq r<q$.  For each positive integer $j$, let
$L_j=\sum_{1\leq r<q}|z_r|^j$ denote the $j$-th moment  of the sequence $(z_r)_{1\leq r<q}$. We have  $L_1\geq 1$ as  $ \chi_{\mathrm{av}}(1)= 1$.  Using Lemma \ref{chi evaluation}, we have $L_1\ll_{\varepsilon}d\,q^{\varepsilon}$,  for every $\varepsilon>0$.   Since $\left|z_r\right|\leq 1$, we get    $L_j\leq L_1$ for every $j\geq 1$.   Now, each coset $D\in\left( \mathbb{Z}/ q \mathbb{Z} \right)^{\times} /\ker(\chi)$ contains exactly $d$ elements. By the 
definition of $F(D)$, we have  $\widetilde{\chi}_{\mathrm{av}}(w)=F(D)$ for every  $w\in D$. As a result, we obtain
 \begin{align*}
\sum_{1\leq v<q} \left|\widetilde{\chi}_{\mathrm{av}}(v)\right|^4 =\sum_D\sum_{v\in D}
\left|\widetilde{\chi}_{\mathrm{av}}(v)\right|^4 =d\sum_D|F(D)|^4 . 
 \end{align*} Hence,  
\begin{align*}
    \sum_{D}\left|F(D)\right|^{4}=\frac{1}{d}\sum_{1\leq v<q}\left|\widetilde{\chi}_{\mathrm{av}}(v)\right|^{4} 
=\frac{1}{dq^{4}}\sum_{1\leq v<q} \Big|\sum_{1\leq r<q}z_r S(v,r,q)\Big|^{4} 
\ll\frac{L_1^{2}q^{3}+L_1^{4}q^{5/2}}{dq^{4}} 
\ll_{\varepsilon}q^{\varepsilon}\left(\frac{d}{q}+\frac{d^{3}}{q^{3/2}}\right),
\end{align*}
where the first inequality comes from \cite[(4.5)]{DK} with $k=2$ and $R=q-1$, and the second inequality comes  from the bound for $L_1$.

\section{ Bounds for Mordell–Weil ranks}
\label{sec:algebraic}
In the preceding section, we established the result for analytic ranks of elliptic curves.
We now prove the corresponding result for the algebraic rank. We retain the notations from preceding sections.
Let $p$ be an odd prime number. Fix  algebraic closures $\overline{\mathbb{Q}}$ and $\overline{\mathbb{Q}}_p$ of $\Q$ and $\Q_p$ respectively, together with an embedding $\iota_p:\overline{\mathbb{Q}}\hookrightarrow\overline{\mathbb{Q}}_p$.
Let $E[p^\infty]$ denote the subgroup of points of $p$-power order in $E(\overline{\mathbb{Q}})$. For a number field $K$, the $p^\infty$-Selmer group of $E$ over $K$ is defined by
\[
0\longrightarrow \sel_{p^\infty}(E/K) \longrightarrow H^1(K,E[p^\infty]) \longrightarrow \prod_v H^1(K_v,E)[p^\infty],
\]
where $v$ runs over all places of $K$. Let $X_{p^\infty}(E/K)$ be the Pontryagin dual of $\sel_{p^\infty}(E/K)$.
Recall that $q$ is a primes number, $K_q=\Q(\zeta_q)$ and $G_q=\gal(K_q/\mathbb{Q})$. Then $E(K_q)\otimes_{\mathbb{Z}}\overline{\mathbb{Q}}$ and $X_{p^\infty}(E/K_q)\otimes_{\mathbb{Z}_p}\overline{\mathbb{Q}}_p$ are representations of $G_q$. For a $G_q$-module $V$ and a character $\chi:G_q\to\overline{\mathbb{Q}}^{\times}$, write
\[
V^\chi=\{v\in V:\sigma v=\chi(\sigma)v\text{ for every }\sigma\in G_q\}.
\]
Let $\chi_p=\iota_p\circ\chi$. With the convention that $L(E,\chi,s)$ denotes the twist corresponding to the character $\chi$, the twisted Birch--Swinnerton-Dyer(BSD) conjecture predicts
\[
\ord_{s=1/2}L(E,\chi,s) = \dim_{\overline{\mathbb{Q}}}
\bigl(E(K_q)\otimes_{\mathbb{Z}}\overline{\mathbb{Q}}\bigr)^{\chi^{-1}}
=\dim_{\overline{\mathbb{Q}}_p} \bigl(X_{p^\infty}(E/K_q)\otimes_{\mathbb{Z}_p}\overline{\mathbb{Q}}_p\bigr)^{\chi_p},
\]
where the second equality uses the finiteness of the relevant $p$-primary component of the Tate--Shafarevich group, as predicted by BSD.

\begin{theorem}\label{vanish}
Let $E/\mathbb{Q}$ be a fixed elliptic curve of conductor $N$, and let $K=\mathbb{Q}(\zeta_q)$, where  $q$ is sufficiently large prime depending on $E$ and $ \varepsilon $, satisfying  $ (q,N)=1$.
  Let $\chi$ be a primitive Dirichlet character modulo $q$ such that $ \ord(\chi)> q^{\frac{7}{10}+\epsilon}$.  Then  
\[ \dim_{\overline{\mathbb{Q}}}
\bigl(E(K_q)\otimes_{\mathbb{Z}}\overline{\mathbb{Q}}\bigr)^{\chi^{-1}}=0.\]
Furthermore, $ \dim_{\overline{\mathbb{Q}}_p}
\bigl(X_{p^\infty}(E/K_q)\otimes_{\mathbb{Z}_p}\overline{\mathbb{Q}}_p\bigr)^{\chi_p}=0$  for every prime number $p$.
\end{theorem}
\begin{proof}
Let  $\chi$ be a  Dirichlet character modulo $q$ of order $ \ord(\chi)> q^{\frac{7}{10}+\epsilon}$. Then $\ord_{s=1/2}L(E,\chi,s)=0$.  Now the theorem follows from a deep result by Kato relating zeros of a certain  $p$-adic zeta function with the Selmer corank (see \cite[Corollary 14.3]{Ka}). 
\end{proof}
Recall that for a number field $K$, the $p$-Selmer group of $E$ is defined as 
\[  0\longr Sel_p(E/K)\longr H^1(K,E[p]) \longr \prod_v H^1(K_v,E).  \]
 Let $S_K$ be the set of primes of $K$ containing the prime divisors of the conductor $N_E$, the primes dividing $p$ and archimedean primes. Let $K^S$ be the maximal extension of $K$ unramified outside $S$. Then it is well known that (\cite[Chap.~X, Cor.~4.4]{Si})
 \begin{equation}\label{Sel}
 Sel_p(E/K)\subset H^1(K^S/K,E[p]).  
 \end{equation}

By an \'etale algebra over $K$, we mean the affine algebra corresponding to a finite ´etale scheme over $K$ (see for instance \cite[\S 2]{SS}).
For an \'etale algebra $A$ over $K$, define
\[
A(S,p)= \left\{ [a]\in A^\times/A^{\times p} :v_{\mathfrak P}(a)\equiv 0 \pmod p
\text{ for every prime } \mathfrak P\notin S \right\}.
\]
 For our purpose, we take $A$ to be the  \'etale algebra  corresponding to $E[p]\setminus \{O\}$. Then  (see \cite[Corollary 5.1]{SS})
\begin{equation}\label{H1}
H^1(K^S/K,E[p])\subset A(S,p).    
\end{equation}
Since  $A$ is separable, $A=\prod_i^r A_i$ for finite field extensions of $K$ (in particular an \'etale $K$-algebra). Let $S_i$ be the primes of $A_i$ above $S$. Define
\begin{align*}
    \mathcal O_{A_i,S_i} = \{x\in A_i:v_{\mathfrak p}(x)\ge 0 \text{ for all }\mathfrak p\notin S_i\},
\qquad \mathcal O_{A,S} = \prod_i\mathcal O_{A_i,S_i}.
\end{align*}
Also, $ \operatorname{Cl}(\mathcal O_{A,S}) = \prod_i \operatorname{Cl}(\mathcal O_{A_i,S})$ where $\operatorname{Cl}(\mathcal O_{A_i,S})$ denotes the $S_i$-class group of $A_i$.  There is a short exact sequence
\begin{equation}\label{exact}
0 \longrightarrow \mathcal O_{A,S}^{\times}/\mathcal O_{A,S}^{\times p}\longrightarrow A(S,p) \longrightarrow \operatorname{Cl}(\mathcal O_{A,S})[p] \longrightarrow 0.
\end{equation}

Indeed, if \([a]\in A(S,p)\), then the fractional \(S\)-ideal generated
by \(a\) is of the form $ (a)=\mathfrak a^{\,p}.$ The final map sends \([a]\) to the ideal class \([\mathfrak a]\). Its kernel consists precisely of classes represented by \(S\)-units.
See \cite[Proposition~12.6]{PS}; see also \cite[\S5]{SS}. We mention that results quoted from \cite{PS} work for all primes $p$, including $p=2$. We note that it is assumed in \cite{SS} that $p$ is an odd prime throughout. 

\begin{lemma}\label{unitbound}
 Suppose that $q$ is coprime to $Np$. Let $t|\varphi(q)$ and $K$ be a subextension of $\Q(\mu_q)$ such that $[K:\Q]=t$. Then  for each $1\leq i\leq r$   
 \[ 
 \dim_{\mathbb{F}_p} (\mathcal O_{A_i,S_i}^{\times}/{\mathcal O_{A_i,S_i}^{\times}}^p) \ll_{E,p} t.
 \]
\end{lemma}
\begin{proof}
 From the Dirichlet unit theorem 
for each $i$, 
\[ \mathcal O_{A_i,S}^{\times} \cong \Z^{r_1(A_i)+r_2(A_i)-1 +\# S_i(fin)}\oplus \mu(A_i),  \]
where $r_1(A_i)$ denotes the number of real and $r_2(A_i)$ denotes the number of complex places of $A_i$, $S_i(fin)$ denotes the number of finite places in $S_i$ and $\mu(A_i)$ denotes the group of roots of unity in $A_i$.  Since $\mu(A_i)$ is cyclic, $\mu(A_i)/\mu(A_i)^p$ has rank at most one.  Note that $[A_i:\Q]=[A_i:K][K:\Q]$. We have that $[A_i:K]$ is bounded depending only on $p$ and $E$, and it is independent of $q$ and $t$. Let $j$ be the number of primes divisors of $pN_E$ in $\Z$. Then  $S_i(fin)\leq j[K:\Q][A_i:K]$. We have that $[A_i:K]$ is independent of $q$ or $t$. We have $S_i(fin)\ll_{E,p} [K:\Q]=t$. 
We have $r_1(A_i)+r_2(A_i)\leq [A_i:\Q]=[A_i:K][K:\Q]=[A_i:K]t$. As a consequence, we get 
\[ \dim_{\mathbb{F}_p} (\mathcal O_{A_i,S_i}^{\times}/\mathcal O_{A_i,S_i}^{{\times}^p}) \ll_{E,p} t .\]   
\end{proof}

The following proposition is a variation of \cite[Theorem 4.10]{Na} that gives a uniform bound for the class group for varying $t=t(q)$. In \cite{Na}, the class group is bounded as the degree is fixed and the discriminant is varying. However, in our case, both vary, with the degree and discriminant depending on each other.

\begin{proposition}\label{CLbound}
Let $F/\mathbb{Q}$ be a fixed number field of degree
$[F:\mathbb{Q}]=m$
 and absolute discriminant $D_F=|d(F)|$.
For each prime $q$ such that $(q,D_F)=1$, let $K=K_t\subseteq \mathbb{Q}(\mu_q)$
be a subfield of degree $[K:\mathbb{Q}]=t=t(q)\ge 2,$
and put $L=FK$.
Then
\begin{equation}
h(FK) \le\frac{D_F^{\,t/2}q^{\,m(t-1)/2}}{(mt-1)!}
\left(\frac{t}{2}\log D_F +\frac{m(t-1)}{2}\log q +mt-1 \right)^{mt-1}. \notag
\end{equation}
In particular, uniformly for $t=t(q)$,
\begin{equation}
\log h(FK) \le \,(\frac{m(t-1)}2+o(t))\log q \qquad ( \textrm{as }q\to\infty),
\end{equation}
where the $o(t)$ is uniform even when $t=t(q)$ varies with $q$.
\end{proposition}

\begin{proof}
Since $K/\mathbb{Q}$ is an abelian subextension of
$\mathbb{Q}(\mu_q)/\mathbb{Q}$, the conductor--discriminant formula gives
\[
|d(K)|
=
\prod_{\chi\in X(K)} f(\chi),
\]
where $X(K)$ is the group of Dirichlet characters corresponding to $K$
and $f(\chi)$ denotes the conductor of $\chi$.
Because $q$ is a  prime, every nontrivial character modulo $q$ has
conductor $q$. Moreover, $\#X(K)=[K:\mathbb{Q}]=t.$
Thus, $X(K)$ consists of the trivial character, of conductor $1$, and
$t-1$ nontrivial characters, each of whose conductor is $q$. Hence $D_K:=|d(K)|= q^{t-1}.$ Since $(q,D_F)=1$, we have
$(D_K,D_F)=1.$ In
particular, $F$ and $K$ are linearly disjoint over $\mathbb{Q}$, and the discriminant formula for the compositum of fields with relatively prime discriminants gives $[L:\mathbb{Q}]=mt$ and 
\begin{equation}\label{dis}
D_L:= |d(L)| = |d(F)|^t |d(K)|^m =  D_F^t q^{m(t-1)}.
\end{equation}

From \cite[Theorem 6.5]{Le} we get the following upper bound on the class group of $L$: 
\[
\frac{\sqrt{D_L}}{(mt-1)!}
\left( \frac12\log D_L+mt-1 \right)^{mt-1}.
\]
By equation \eqref{dis},  $ \sqrt{D_L} \leq  D_F^{t/2}q^{m(t-1)/2}, $ and  hence $ \log D_L \leq  t \log D_F  + m(t-1) \log q. $ Substituting this bound, we get
\begin{align*}
    &  \qquad \le \frac{D_F^{t/2}q^{m(t-1)/2} }{ (mt-1)! }\left(
\frac{t}{2}\log D_F + \frac{m(t-1)}{2}\log q + mt-1 \right)^{mt-1} \\
& \qquad  \leq D_F^{t/2}q^{m(t-1)/2} \left[ \exp\left( 1+ \frac{ t\log D_F+m(t-1)\log q}{ 2(mt-1)} \right) \right]^{mt-1} \\
&\Rightarrow \log  h(FK) \leq \frac{m(t-1)}2\log q+(mt-1)\log\log q+O_{F,m}(t)  \le \,(\frac{m(t-1)}2+o(t))\log q.
\end{align*}
\end{proof}

Let $h^i:=|\operatorname{Cl}(\mathcal O_{A_i})|$ be the class number of $A_i$. Then $|\operatorname{Cl}(\mathcal O_{A_{i,S}})|\leq h^i$. Let $h^i_p$ denote the $p$-class number of $A_i$, that is the size of the $p$-primary part of the class group. Let us write  $h_p^i=p^s$. Then $\rank \operatorname{Cl}(\mathcal O_{A_i})[p]\leq s =\log h_p^i/ \log p\leq \log h^i/\log p\le \log h^i$  for $p>2$. 

\begin{lemma}\label{pCLbound}
Let $t|\varphi(q)$, and $K$ be a subextension of $\Q(\mu_q)$ such that $[K:\Q]=t$ and $p$ be a prime number. Then,  $\dim_{\mathbb{F}_p} \operatorname{Cl}(\mathcal O_{A,S})[p] \ll_{E,p} t \log q.$
\end{lemma}

\begin{proof}
Recall that $A=\prod_i^r A_i$ is the \'etale algebra associated to $E[p]\setminus O$ over $K$.  Let $B=\prod_i^{r'} B_i$ be the etale algebra of $E[p]\setminus O$ over $\Q$ where $B_i$ is a number field for each $i$. By choosing a large $q$ coprime to $pN_E$, we may assume that $B_i$ is unramified at $q$ for each $i$. We get  $B_i\cap K=\Q$ for each $i$ and, as a consequence $r=r'$ and $A_i=KB_i$. Now it follows from Proposition \ref{CLbound}, that the dimension satisfies the inequality  $\dim_{\mathbb{F}_p} \operatorname{Cl}(\mathcal O_{A_i})[p]\leq s \leq \log h^i\leq \Big([B_i:\Q](t-1) +o(t) \Big)\log q$ as $q\rightarrow \infty $ for all $t\geq 2$. For $t=1$, we have $K=\mathbb Q$ and $A_i=B_i$. The relevant class groups are fixed, so the desired estimate follows immediately. Hence we get $\dim_{\mathbb{F}_p} \operatorname{Cl}(\mathcal O_{A,S})[p]\le \dim_{\mathbb{F}_p} \operatorname{Cl}(\mathcal O_{A})[p]\leq \Big([B:\Q](t-1)+o(t) \Big)\log q$ as $q \rightarrow \infty $.

\end{proof}

\begin{theorem}\label{Selbound}
Let $E$ be an elliptic curve defined over $\Q$ and let $K_t$ vary over subextensions of $\Q(\mu_q)$ of degree $t$ over $\Q$. Then for every odd prime $p$, we have $\dim_{\mathbb{F}_p} Sel_p(E/K)\ll_{E,p} t \log q .$ 
\end{theorem}
\begin{proof}
From equations \eqref{Sel}, \eqref{H1} and \eqref{exact} we get that 
\[ \dim_{\mathbb{F}_p} Sel_p(E/K_t)\le  \dim_{\mathbb{F}_p} (\mathcal O_{A,S}^{\times}/\mathcal O_{A,S}^{{\times}^p}) +  \dim_{\mathbb{F}_p} \operatorname{Cl}(\mathcal O_{A,S})[p]. \]
Now the theorem follows from Lemma \ref{unitbound} and Lemma \ref{pCLbound}.
\end{proof}

\begin{corollary}\label{Selchibound}
Let $E$ be an elliptic curve defined over $\Q$ and let $\chi_t$ vary over characters of  $\gal(\Q(\mu_q)/\Q)$ of order $t$ over $\Q$.  Then $\dim_{\overline \Q} ((E(\Q(\mu_q))\otimes \overline{\Q})^{\chi_t} \ll_{E} \log q\log \log q  $.    
\end{corollary}
\begin{proof}
Let $\chi_t$ be a character of order $t$ of $\gal(\Q(\mu_q)/\Q)$. Let $K_t:=\Q(\mu_q)^{\ker{\chi_t}}$. Then $[K_t:\Q]=t$. From the action of $\gal(\Q(\chi_t)/\Q)$ on character eigenspaces, we get that $\dim_{\overline \Q} (E(K_t)\otimes \overline{\Q})^{\chi_t}=\dim_{\overline \Q} (E(K_t)\otimes \overline{\Q})^{\chi_t^\sigma}$ for all $\sigma \in \gal(\Q(\chi)/\Q)$. 
Therefore $\varphi(t)\dim_{\overline \Q} (E(K_t)\otimes \overline{\Q})^{\chi_t}\leq \dim_{\overline \Q} (E(K_t)\otimes \overline{\Q})=\rank E(K_t) \leq \dim_{\mathbb{F}_p} Sel_p(E/K_t) \ll_{E,p} t \log q  $.  
It follows from Theorem \ref{Selbound} that
$\dim_{\overline \Q} (E(K_t)\otimes \overline{\Q})^{\chi_t} \ll_{E} t/\varphi(t)\log q \ll \log q \log \log 3t \ll \log q \log \log q  $. The factor of $3t$ has been added instead of $t$ to avoid getting a negative bound for $t=1,2$. Furthermore, the dependence on $p$ has now been removed as we can choose any prime $p$. Now, the corollary follows from the fact that $\dim_{\overline \Q} (E(K_t)\otimes \overline{\Q})^{\chi_t}=\dim_{\overline \Q} (E(\Q(\mu_q))\otimes \overline{\Q})^{\chi_t}$
\end{proof}

\begin{theorem}\label{MWchibound}
Let $E$ be an elliptic curve defined over $\Q$. Let $q$ be a prime number satisfying  $ (q,N)=1$.  Then, for every $\epsilon>0$ and every sufficiently large $q$ depending on $\epsilon$, we have $ \rank E(\Q(\mu_q)) \ll_{E,\epsilon} q^{7/10+\epsilon}.$
\end{theorem}
\begin{proof}
Let $\eta>0$, to be chosen in terms of $\epsilon$, and put $H=q^{7/10+\eta}.$ 
By the preceding vanishing Theorem \ref{vanish}, a character $\chi$ of $\Gal(\Q(\mu_q)/\Q)$ can contribute nontrivially to $E(\Q(\mu_q))\otimes\overline{\Q}$ only if $\ord(\chi)\leq H.$ Note that $\Gal(\Q(\mu_q)/\Q)$ has a character of order $t$ iff $t|\varphi(q)$ and the number of characters of exact order $t$ is $ \varphi(t)$.  
  Therefore,
\begin{align*}
\#\left\{ \chi \bmod q :\ord(\chi)\leq H\right\}= \sum_{t \mid q-1, \ t\leqslant H} \varphi(t) \ll  \sum_{t \mid q-1, \ t\leqslant H} t \ll H \tau(q-1)   \ll_{\eta} Hq^{\eta},
\end{align*}
where $\tau(n)$ denotes the number of positive divisors of $n$, and we
have used the standard estimate $\tau(n)\ll_{\eta}n^{\eta}.$
On the other hand, for every character $\chi$ which contributes to the rank, using  Corollary~\ref{Selchibound}, we get   $ \dim_{\overline{\Q}}\left(E(K_q)\otimes\overline{\Q}\right)^{\chi} \ll_{E,p}\log q \log \log q. $ Hence, decomposing into character-isotypic components, we obtain
\begin{align*}
\dim_{\overline{\Q}}\left(E(K_q)\otimes\overline{\Q}\right)= \sum_{\chi\bmod q}\dim_{\overline{\Q}}\left(
E(K_q)\otimes\overline{\Q}\right)^{\chi} & \ll_{E,p}(\log q \log \log q)\#\left\{\chi\bmod q :
\operatorname{ord}(\chi)\leq H\right\} \\
&\ll_{E,\eta}q^{7/10+2\eta}\log q \log \log q \ll_{E,\eta} q^{7/10+3\eta}.
\end{align*}

Taking $\eta=\epsilon/3$ proves the theorem.
\end{proof}

\begin{remark}
Note that for $t|q-1$, $\dim_{\overline{\mathbb{Q}}_p} \bigl(X_{p^\infty}(E/K_t)\otimes_{\mathbb{Z}_p}\overline{\mathbb{Q}}_p\bigr)\leq \dim_{\mathbb{F}_p} Sel_p(E/K)$. As a consequence, by an argument similar to the proof of  Theorem \ref{MWchibound}, we also have  that for every sufficiently large $q$ depending on $\epsilon$,  $ \dim_{\overline{\mathbb{Q}}_p} \bigl(X_{p^\infty}(E/K_t)\otimes_{\mathbb{Z}_p}\overline{\mathbb{Q}}_p\bigr) \ll_{E,\epsilon} q^{7/10+\epsilon} .$
\end{remark}

\begin{remark} Let $E$ be an elliptic curve defined over $\Q$. Let $q$ be a prime  such that $ (q,N)=1$.
\begin{enumerate}
\item The above theorem \ref{MWchibound} implies that for every $\epsilon >0$ 
\[
\frac{\rank E(\Q(\mu_q))}{[\Q(\mu_q):\Q]} \ll_{E,\epsilon} q^{-3/10+\epsilon}.
\]
In particular, this says that the growth of the Mordell-Weil rank of $E$ over the $q$-th cyclotomic extension is strictly less than the growth of the degree of the extension. 
\item  Using the fact that 
\[
\lim_{q\to\infty} \frac{\#\{\chi \pmod q : \ord(\chi)\le  q^{\frac{7}{10} + \eta}\}}{ \phi(q)}=0,  \ \ \ 0 < \eta < \frac{3}{10}, 
\]
we have
\[
\lim_{q \to\infty} \frac{\#\{\chi \pmod q : \dim_{\overline{\mathbb{Q}}} \bigl(E(K_q)\otimes_{\mathbb{Z}} \overline{\mathbb{Q}}\bigr)^{\chi^{-1}}\neq 0\}}{\phi(q)} =0.
\]
 
 \item 
Let $P_1(q-1)$ denote the largest prime factor of $q-1$,
and define
\[
\theta_1 :=
\limsup_{\substack{q\to\infty\\ q\text{ prime}}}
\frac{\log P_1(q-1)}{\log q}.
\]
It is known that $\theta_1\geq 0.679$. Suppose that
$q$ is a sufficiently large prime satisfying
$P_1(q-1)>q^{0.7+\varepsilon}$, and let $K$ be the unique
intermediate field of $K_q/\Q$ of degree $P_1(q-1)$
over $\Q$. Since $\gal(K/\Q)$ is cyclic of prime order,
every non-trivial character of $\gal(K/\Q)$ has order
greater than $q^{0.7+\varepsilon }$. Consequently, by our result,
\[
\rank E(K)=\rank E(\Q).
\]
Thus, a modest improvement in the known bounds for
large prime factors of shifted primes, establishing
that $P_1(q-1)>q^{0.7+\varepsilon}$ for a positive-density set
of primes $q$, would, in conjunction with our result,
yield a corresponding family of cyclic extensions
of prime degree over which the Mordell--Weil rank
of $E$ remains unchanged. This illustrates an
interesting connection between the distribution of
large prime factors of shifted primes and the stability
of Mordell--Weil ranks in cyclic extensions.
\end{enumerate}

\end{remark}

\end{proof}

\end{document}